\documentclass[a4paper,11pt]{article}
\usepackage[margin=25mm]{geometry}
\usepackage{amsmath,amssymb,amsthm,microtype,xcolor}
\definecolor{inkblue}{RGB}{0,0,114}
\usepackage[colorlinks,allcolors=inkblue,pdfusetitle]{hyperref}
\hypersetup{pdftitle={Degree-two Gopakumar--Vafa invariants of local curves in arbitrary genus}}
\newtheorem{theorem}{Theorem}
\newtheorem{corollary}[theorem]{Corollary}
\newtheorem{proposition}[theorem]{Proposition}
\newtheorem{lemma}[theorem]{Lemma}
\numberwithin{equation}{section}
\newcommand{\Q}{\mathbb Q}\newcommand{\C}{\mathbb C}
\newcommand{\PP}{\mathbb P}\newcommand{\Pic}{\operatorname{Pic}}
\newcommand{\Tot}{\operatorname{Tot}}\newcommand{\Ext}{\operatorname{Ext}}
\newcommand{\Gr}{\operatorname{Gr}}\newcommand{\tr}{\operatorname{tr}}
\newcommand{\pH}{{}^{p}\!{\cal H}}\newcommand{\Jac}{\operatorname{Jac}}
\newcommand{\Poly}{\mathcal A}
\title{Degree-two Gopakumar--Vafa invariants\\ of local curves in arbitrary genus}
\author{Yexu Xing}\date{}
\begin{document}
\makeatletter{\centering{\LARGE\@title\par}\medskip{\large\@author\par}}\makeatother
\smallskip
\begin{abstract}
Building on the work of Ben Davison and Naoki Koseki, we compute the degree-two Maulik--Toda invariants of local curves in every base genus $g\ge2$. We fix a smooth projective curve $C$ and take the total space of a general rank-two bundle $N$ with determinant $\omega_C$. Integrating the spectral-curve contributions over weighted Abel fibres gives the nearby term, including the contribution of reducible curves. Presenting $N$ with quotient line bundles of consecutive degrees then gives two parity identities that determine the full GV polynomial. It agrees with the local Gromov--Witten prediction of Bryan and Pandharipande. For special extension classes, the coefficient in GV genus $g$ can change sign.
\end{abstract}

\section{The degree-two formula}\label{sec:intro}
Fix a smooth connected projective complex curve $C$ of genus $g\ge2$ and write $K=\omega_C$. Given a rank-two bundle $N$ with determinant $K$, let $X=\Tot_C(N)$ and let $[C]$ denote the class of its zero section. For $\beta=2[C]$, write
\[
 F_N(x)=\sum_{h\ge0}n_{h,\beta}(X)x^h
\]
for the Maulik--Toda polynomial of compactly supported stable pure one-dimensional sheaves of class $\beta$ and Euler characteristic one. Set
\[
 \Poly_g(x)=(4+2\sqrt{x})^{g-1}+(4-2\sqrt{x})^{g-1}.
\]
This is a polynomial in $x$ since the odd powers of $\sqrt{x}$ cancel.
\begin{theorem}\label{thm:main}
For every such $C$ and every integer $\ell\ge2g-1$, take a general $L\in\Pic^\ell(C)$ and a general class $[e]\in\PP\Ext^1_C(L,KL^{-1})$. Let $N$ be the middle term of the corresponding extension. Then
\begin{equation}\label{eq:main}
 F_N(x)=x^{2g-1}\Poly_g(x)
       -\frac{x^g}{2}\bigl(x^{g-1}+(4-x)^{g-1}\bigr).
\end{equation}
\end{theorem}
The computation with the $L$-twisted Hitchin map uses the bound $\ell\ge2g-1$. By varying the quotient of the middle term, we obtain the same formula for smaller $\ell$ in Section~\ref{sec:comparison}.
\begin{corollary}\label{cor:lower}
Fix a smooth connected projective complex curve $C$ of genus $g\ge2$ and an integer $\ell\ge\lceil(3g-3)/2\rceil$. For a general $L\in\Pic^\ell(C)$ and then a general $[e]\in\PP\Ext^1_C(L,KL^{-1})$, the middle term $N$ satisfies \eqref{eq:main}.
\end{corollary}
The base curve is arbitrary in both statements and may, in particular, be hyperelliptic. In genera three and four, \eqref{eq:main} gives the respective polynomials
\begin{align*}
 &-8x^3+4x^4+31x^5+8x^6,\\
 &-32x^4+24x^5-6x^6+128x^7+96x^8 .
\end{align*}
In genus three, Corollary~\ref{cor:lower} extends the first formula to quotient degrees $3$ and $4$. For fixed general $L$ of degree at least $2g-1$, the parity of $h^0(C,N)$ determines the sign of the genus-$g$ coefficient for every nonzero extension class, by~\eqref{eq:trace-coefficient}. Other coefficients can change as well. In Appendix~\ref{sec:evaluation}, a genus-two extension defined by evaluation at a point has $n_{5,2[C]}=1$, whereas this invariant vanishes for a general extension with the same quotient.

For $m\in\mathbb Z$, let $n_{h,\beta,m}(X)$ denote Toda's generalized invariant for semistable sheaves of Euler characteristic $m$. When $m$ is even, strictly semistable sheaves can occur. The $\chi$-independence theorem of Kinjo and Koseki~\cite[Theorem 1.7]{KK} gives $n_{h,\beta,m}(X)=n_{h,\beta}(X)$ for every $m$. Thus \eqref{eq:main} applies to all Euler characteristics~\cite[Remark 2.9(2)]{DK}.

Davison and Koseki computed all degree-two coefficients in genus two and the extremal coefficients in higher genus~\cite[Theorems 1.2--1.3]{DK}. We follow their use of vanishing cycles to compute the full polynomial in arbitrary genus. The independent Gromov--Witten calculation uses the local series of Bryan and Pandharipande~\cite[\S8]{BP}. Li~\cite[Theorem 5.1, (37)]{Li} gives the resulting degree-two Gromov--Witten BPS polynomial explicitly. Section~\ref{sec:GW} identifies it with the sheaf-theoretic polynomial in~\eqref{eq:main}.

The proof has two steps. We first group the zeros of a section of $L^2$ by multiplicity. Summing over weighted Abel fibres expresses the Euler integral of the spectral-curve contributions as a single coefficient of a rational function. We then use the fact that the cohomology of the twisted $\mathrm{PGL}_2$ moduli occurs only in even uncentred perverse degrees. Increasing the quotient degree $\ell$ by one shifts the centre by one. Two such quotients of the same $N$ therefore give parity identities of opposite signs and determine $F_N$.

\section{A critical chart and a parity constraint}\label{sec:chart}
Let $M$ be the sheaf moduli space of Theorem~\ref{thm:main}, let $\pi$ be its Hilbert--Chow map, and let $\phi_M$ be the perverse sheaf of vanishing cycles associated with its Calabi--Yau orientation. In the Maulik--Toda definition~\cite{MT}, we use the convention
\begin{equation}\label{eq:MT}
 x=y+2+y^{-1},\qquad
 F_N(x)=\sum_{j\in\mathbb Z}\chi\bigl(\pH^j R\pi_*\phi_M\bigr)y^j .
\end{equation}
Here $\chi$ denotes the Euler characteristic of hypercohomology, and $j$ indexes the centred perverse cohomology sheaves on the Chow space. We use rational coefficients and the perverse normalization of vanishing cycles. Integration against $d\chi$ denotes Euler integration of a constructible function.

Throughout Sections~\ref{sec:chart}--\ref{sec:poles}, assume $\ell=\deg L\ge 2g-1$. Fix a presentation $0\to KL^{-1}\to N\to L\to0$ and set
\[
 V=H^0(C,L),\quad B=H^0(C,L^2),\quad
 k=\ell+1-g,\quad b=2\ell+1-g,\quad d=2g-1+\ell .
\]
The spaces $V$ and $B$ have dimensions $k$ and $b$, respectively, and $d$ is the arithmetic genus of the double spectral curve. By Serre duality, the projective extension class is represented by a linear form $e$ on $B$, up to nonzero scalar. Projection to $C$ sends a sheaf in \eqref{eq:MT} to a rank-two bundle of degree $2g-1$. Tensoring with a fixed line bundle of degree $1-g$ gives a bundle of degree one with the same Hitchin coordinates.

The Kinjo--Masuda chart~\cite[\S5, 5.6--5.7]{KM} realizes the local-curve moduli as a critical locus with potential $e(\tr\Phi^2)/2$ on the smooth moduli of stable $L$-twisted Higgs bundles~\cite[Theorem 3.2]{KK}. The chart restricts to the rank-two stable locus in this degree range~\cite[Corollary 2.3 and Remarks 2.4, 2.9]{DK}. Indeed, if a line subbundle $A\subset E$ destabilizes the projected Higgs bundle, the component of the $N$-valued field from $A$ to $(E/A)\otimes N$ lands in $(E/A)\otimes KL^{-1}$. This component vanishes by degree, so $A$ also destabilizes the original pair. A general $L$ in this range is basepoint free. At $\ell=2g-1$, a base point $p$ would force $L=K(p)$ by Riemann--Roch.

The determinant calculation in~\cite[Proposition 3.8]{KK} gives the chart a Calabi--Yau orientation. A section of $L$ with reduced zero divisor gives the cancellation between $\operatorname{End}E$ and $\operatorname{End}E\otimes L$ in the determinant of cohomology. The remaining factors are constant lines and the trivial determinant lines of endomorphism spaces.

Let $M^0$ denote the moduli of traceless Higgs bundles with varying determinant. Its Hitchin map is
\[
 h:M^0\longrightarrow B,\qquad (E,\Psi)\longmapsto \tr(\Psi^2)/2 .
\]
Write $\Phi=s\,\mathrm{id}+\Psi$, where $s=\tr(\Phi)/2$. In the product coordinates on $V\times M^0$, the quadratic Hitchin coordinate and the Kinjo--Masuda potential take the form
\begin{equation*}
 \tfrac12\tr(\Phi^2)=s^2+h(E,\Psi),\qquad
 \tfrac12 e(\tr(\Phi^2))=q_e(s)+e(h(E,\Psi)),\qquad q_e(s)=e(s^2).
\end{equation*}
Thus the second coordinate is $a=h(E,\Psi)$ on the product base and $s^2+a$ in the power-sum coordinates. This distinction affects the trace factor. For the potential $e\circ h$, which is independent of $s$, the product calculation in~\cite[Lemma 2.10]{DK} gives the shifted constant sheaf $\Q_V[k]$ in the trace direction, with Euler characteristic $(-1)^k$. For the Kinjo--Masuda potential, the summand $q_e(s)$ contributes its own vanishing cycles.

Let $R_e\subset V$ be the radical of $q_e$, of dimension $c_e$. On a complement of $R_e$, the quadratic form is nondegenerate. Thom--Sebastiani then identifies $\phi_{q_e}(\Q_V[k])$ with $\Q_{R_e}[c_e]$ extended by zero, up to a constant one-dimensional factor. The trace factor therefore has Euler characteristic $(-1)^{c_e}$.

For general $e$, the radical is zero. To see this, choose $k$ points at which evaluation, after trivializing the fibres of $L$, gives a basis of $V^\vee$. Taking $e$ to be the sum of the corresponding evaluations on $L^2$ makes $q_e$ a sum of $k$ independent squares. Nondegeneracy is open. For a general extension the trace factor is thus a skyscraper sheaf in perverse degree zero, with Euler characteristic $+1$.

The generic fibre of $h$ is a Jacobian of dimension $d$, so $\dim M^0=b+d$. Set
\[
 P_j=\pH^j Rh_*\Q_{M^0}[b+d],\qquad
 H_\ell(y)=\sum_j\chi(B,P_j)y^j,\qquad D_a(y)=\sum_j\chi((P_j)_a)y^j.
\]
The notation $H_\ell$ suppresses the choice of $L$. The spectral cycle identifies the Hitchin and Hilbert--Chow images~\cite[Remark 2.15]{KK}. For the chart orientation,~\cite[Proposition 3.10]{KK} identifies the vanishing-cycle sheaf on the coarse moduli space with that of the Hitchin potential. Projection to the $L$-Hitchin base is finite on the local-curve image, so its pushforward preserves perverse degrees and Euler characteristics~\cite[Lemma 3.9 and (3.12)]{KK}. On the traceless factor, proper pushforward along $h$ commutes with vanishing cycles. For general $e$, applying the conic vanishing-cycle triangle to each $P_j$ gives
\begin{equation}\label{eq:diff}
 U=\{a\in B:e(a)=1\},\qquad
 F_N(x)=H_\ell(y)-\int_U D_a(y)\,d\chi(a).
\end{equation}
Higgs scaling contracts the base to the origin and identifies all slices $e(a)=\varepsilon$ for $\varepsilon>0$. Contraction gives $\chi(B,P_j)=\chi((P_j)_0)$, and the nearby cycles have Euler characteristic $\chi(U,P_j|_U)$~\cite[Lemmas 2.11--2.12]{DK}. The shift $[-1]$ in the perverse vanishing-cycle triangle accounts for the minus sign in~\eqref{eq:diff}. For any nonzero $e$, the same triangle computes the traceless contribution. Taking the external product with the trace sheaf on $R_e$, which is concentrated in perverse degree zero, multiplies the right-hand side of~\eqref{eq:diff} by $(-1)^{c_e}$.

\begin{lemma}\label{lem:parity}
 The character $H_\ell(y)/x^g$ is a Laurent polynomial in $y$, and
 \[
 (H_\ell/x^g)(-y)=(-1)^k(H_\ell/x^g)(y).
 \]
\end{lemma}
\begin{proof}
After base change by multiplication by two on the determinant Jacobian, the varying-determinant system becomes the product of $\Jac(C)$ and the fixed-determinant traceless system. The deck group acts by translations on $\Jac(C)$ and hence trivially on its rational cohomology. Taking invariants retains the full Jacobian cohomology and the invariant part of the fixed-determinant cohomology. The latter is the $\mathrm{PGL}_2$ cohomology. This product respects perverse degree~\cite[\S2.4 and Theorem 4.2.3]{dCHM}, and the centred Jacobian character is $y^{-g}(1+y)^{2g}=x^g$.

For $\deg L>2g-2$, de Cataldo--Hausel--Migliorini identify the uncentred perverse filtration on the $\mathrm{PGL}_2$ cohomology with the grading in which every tautological generator has weight two~\cite[Definition 1.2.11 and Theorem 4.2.2]{dCHM}. Thus only even uncentred weights occur. Centring subtracts the relative dimension $d-g=\ell+g-1$ of the $\mathrm{PGL}_2$ map from each weight. By the decomposition theorem, the hypercohomology of each perverse summand agrees, up to a cohomological shift, with the corresponding graded piece. A zero graded piece therefore contributes nothing to the character. Every exponent that occurs has parity $d-g\equiv k\pmod 2$.
\end{proof}

\section{Spectral curves and the contribution of squares}\label{sec:fibre}
For $a\in U$, the spectral curve $Y_a\subset\Tot_C(L)$ has equation $v^2=a$. Its covering algebra is $\mathcal O_C\oplus L^{-1}$, so its arithmetic genus is $d=2g-1+\ell$ and $H^0(\mathcal O_{Y_a})=\C$. The latter equality gives connectedness, and $a\ne0$ gives reducedness. Write $\operatorname{div}(a)=\sum_{i=1}^r m_i p_i$ with the $p_i$ distinct. Above each $p_i$ lies a single point with local analytic equation $v^2=z^{m_i}$. Define
\[
 P_m(T)=\sum_{j=0}^{\lfloor m/2\rfloor}\binom{m-j}{j}(-T)^j,\qquad
 {\bf1}_{\rm sq}(a)={\bf1}_{\{a=s^2\text{ for some }s\in V\}} .
\]
\begin{proposition}\label{prop:stalk}
For general $L$, any nonzero $e\in B^\vee$ and every $a\in U$, the unshifted stalk character is
\begin{equation}\label{eq:stalk}
 D_a(y)=(-1)^b x^d\prod_{i=1}^rP_{m_i}(x^{-1})
          +(-1)^{b+d}{\bf1}_{\rm sq}(a)x^{2g-1}.
\end{equation}
\end{proposition}
\begin{proof}
To compute the stalk, we first check that the Hitchin family induces the intrinsic perverse filtration of the reduced spectral curve. For each tuple $m$ of positive weights with sum $2\ell$, consider the weighted Abel map
\[
 A_m:C^r\longrightarrow\Pic^{2\ell}(C),\qquad
 (p_i)\longmapsto\mathcal O_C\bigl(\textstyle\sum_i m_ip_i\bigr).
\]
Properness and generic smoothness imply that a general $L^2$ is a regular value of each dominant $A_m$ and lies outside the image of every nondominant $A_m$. The conditions hold simultaneously for general $L$ because there are only finitely many such maps and the squaring map $\Pic^\ell(C)\to\Pic^{2\ell}(C)$ is finite and surjective. At a tuple of distinct points, the dual differential sends a canonical differential to its evaluations at the $p_i$, multiplied by the nonzero weights $m_i$. Its injectivity gives $H^0(K(-\sum p_i))=0$ for each divisor in $|L^2|$ with this support.

The regular-value condition gives the required deformations at the singular points. By Serre duality, the line bundle $L^2(-\sum_i(m_i-1)p_i)\simeq\mathcal O_C(\sum_i p_i)$ has vanishing $H^1$. Hence evaluation of $H^0(L^2)$ on the subscheme $\sum_i(m_i-1)p_i$ is surjective. In local coordinates the target is the direct sum of the deformation spaces $\C[z]/(z^{m_i-1})$. Since $a$ maps to zero in this sum and $e(a)=1$, subtracting $e(v)a$ from any lift $v\in B$ gives a lift in $T_a U=\ker(e)$. Surjectivity on this tangent space implies that the relative Hilbert schemes of all lengths are smooth along the fibre~\cite[Theorem 4.16(iii)]{MSV}.

Spectral correspondence identifies the Hitchin fibre with a fine compactified Jacobian $\overline J_a$~\cite[Example 4.13]{MSV}. In the split case each component has half the total polarization degree, so odd Euler characteristic rules out a strictly semistable splitting. Together with the local deformation calculation, this allows us to apply~\cite[Corollary 1.12]{MSV} to the stalk over $B$ at $a$.

For a connected reduced curve $Y$ let
\[
 Z_Y(t)=t^{1-p_a(Y)}\sum_{n\ge0}\chi(Y^{[n]})t^n,\qquad
 W_a(t)=\sum_j\chi\bigl(\Gr_P^j H^*(\overline J_a)\bigr)t^j .
\]
Here $Y^{[n]}$ denotes the Hilbert scheme of $n$ points. The index $j$ records uncentred perverse degree, while the Euler characteristic on each graded piece is taken in cohomological degree. The connected term of the reduced-curve Macdonald formula is
\begin{equation}\label{eq:msv}
 Z_a^{\rm conn}(t):=\frac{t^{1-d}}{(1-t)^2}W_a(t)
    =Z_{Y_a}(t)-{\bf1}_{\rm sq}(a)Z_C(t)^2.
\end{equation}
A rational square root of the regular section $a$ is regular. Hence $Y_a$ is reducible precisely when $a=s^2$ for a section $s$ of $L$. Its components are then the graphs of $s$ and $-s$. In the exponential formula of~\cite[Corollary 1.12]{MSV}, the coefficient of their union includes the product of the two single-component terms with multiplicity one. Subtracting the product $Z_C(t)^2$ gives the connected term in~\eqref{eq:msv}. With $u=(1-t)^2/t$, the symmetric-product formula gives $Z_C(t)=u^{g-1}$.

In the unshifted direct image, the contribution to $\Gr_P^j$ comes from the stalk of $P_{j-d}[-b-j]$. The shift $[-b-j]$ contributes $(-1)^{b+j}$ to the Euler characteristic, so
\begin{equation}\label{eq:shift}
 D_a(y)=(-1)^b y^{-d} W_a(-y)
       =(-1)^{b+d-1}x Z_a^{\rm conn}(-y).
\end{equation}
To compute $Z_{Y_a}$, apply the Hilbert-scheme/HOMFLY formula~\cite{Maulik} in the normalization of~\cite[(3.3)--(3.4)]{DK}. A point of type $v^2=z^m$ contributes the local factor
\[
 (1-t)^{m-1} P_m\!\left(-t/(1-t)^2\right)
\]
to the unnormalized Hilbert series, in addition to the common factor $(1-t)^{-\chi(Y_a)}$. To check the normalization, write $t=w^2$ and $c=w^{-1}-w$. The two-strand skein relation gives $w^{m-1}G_m(c)$, where $G_0=c^{-1}$, $G_1=1$ and $G_m=cG_{m-1}+G_{m-2}$. Induction gives the displayed local factor, including the case $m=1$. Counting points in the fibres of the double cover gives $\chi(Y_a)=2(2-2g)-r$. Since $\sum_i(m_i-1)=2\ell-r$, the combined exponent of $1-t$ is $2d-2$. Thus
\[
 Z_{Y_a}(t)=u^{d-1}\prod_i P_{m_i}(-1/u).
\]
At $t=-y$ we have $u=-x$. Substituting in \eqref{eq:msv} and then in \eqref{eq:shift} yields \eqref{eq:stalk}.
\end{proof}

Under $U\simeq |L^2|\setminus\PP(\ker e)$, the square locus consists of the points $[s^2]$ with $e(s^2)\ne0$. The map $[s]\mapsto[s^2]$ from $\PP V$ is a homeomorphism onto its image, so the square locus is homeomorphic to the complement of $q_e=0$ in $\PP V$. Suppose now that $q_e$ is nondegenerate. The affine quadric $q_e(s)=1$ is a double cover of this complement and retracts onto $S^{k-1}$. Indeed, in coordinates $\sum z_i^2=1$, the real and imaginary parts are orthogonal. As the imaginary part contracts to zero, the defining equation determines the length of the real part. Dividing the Euler characteristic of the sphere by the degree of the cover gives
\begin{equation}\label{eq:epsilon}
 \epsilon_k=\frac{1-(-1)^k}{2}.
\end{equation}
For odd $k$, the exponent $b+d=3\ell+g$ is even. For even $k$, $\epsilon_k$ vanishes. In either case the integral of the second term in \eqref{eq:stalk} is $+\epsilon_k x^{2g-1}$.

\section{Euler integration on weighted Abel fibres}\label{sec:abel}
Write $\mathcal U=|L^2|\setminus\PP(\ker e)$ and put
\[
 I_{g,\ell}(T)=\int_{\mathcal U}\prod_{p\in\operatorname{supp}D}
 P_{\operatorname{mult}_p D}(T)\,d\chi(D).
\]
The zero divisor records multiplicities at distinct points. For the integral it is convenient to allow the points to coincide and sum their assigned weights at each collision. The logarithm of the local generating series gives the coefficients for this sum.
\begin{proposition}\label{prop:coeff}
 For general $L$ and $e$ one has
\begin{equation}\label{eq:coeff}
 I_{g,\ell}(T)=[z^{2\ell-g}]
 \frac{(1-4Tz+Tz^2)^g}{(1-z+Tz^2)(1-Tz^2)}.
\end{equation}
\end{proposition}
\begin{proof}
Fix an ordered tuple $w=(w_1,\ldots,w_r)$ of positive weights with sum $2\ell$. The divisor map sends a point of the smooth projective fibre $A_w^{-1}(L^2)$ to its weighted divisor in $|L^2|$. Let $E(w)$ denote the Euler characteristic of the inverse image of $\mathcal U$, with $E(w)=0$ when the fibre is empty. Write $\eta_i$ for the pullback of the point class from the $i$th factor of $C^r$. The hyperplane of divisors through a fixed point pulls back with multiplicity $w_i$ along the corresponding divisor in the $i$th coordinate. Thus the pullback of the hyperplane class to the Abel fibre is $\sum_i w_i\eta_i$. This calculation takes place on the symmetric product before restriction to the fibre, so it applies along the diagonals as well.

The normal bundle of a nonempty fibre is the trivial bundle with fibre the tangent space to the Picard variety at $L^2$. By Bertini, the inverse image of a general hyperplane is smooth or empty. Subtracting its Euler characteristic from that of the fibre and applying Gauss--Bonnet and adjunction gives
\begin{equation}\label{eq:GB}
 E(w)=\int_{C^r} A_w^*[\mathrm{pt}]\,
       \frac{\prod_i(1+(2-2g)\eta_i)}{1+\sum_i w_i\eta_i}.
\end{equation}
There are only finitely many weight tuples, so one general hyperplane suffices for all of them. If $r<g$, the general fibre is empty. Suppose $r\ge g$. A product of $r-g$ point classes fixes the corresponding coordinates of $C^r$. Let $I$ index the $g$ remaining factors. The integral of $A_w^*[\mathrm{pt}]$ over these factors is $g!\prod_{i\in I}w_i^2$.

To obtain the weight factor, express the point class of the Picard variety as a product of $2g$ degree-one classes in a symplectic basis. Each class pulls back to the sum of its Abel pullbacks from the curve factors, with coefficient $w_i$ on the $i$th factor. Integration selects precisely the terms of degree two on each remaining factor. Each such term therefore carries the factor $\prod_{i\in I}w_i^2$. What remains is the degree of the ordinary ordered Abel map $C^g\to\Pic^g(C)$. By Riemann--Roch, a general line bundle of degree $g$ has a unique section up to scalar, since the special bundles lie in a translate of the inverse of the degree-$(g-2)$ effective locus. Divisors with a repeated point have image of dimension at most $g-1$. The general divisor is therefore reduced and has $g!$ orderings. The fixed coordinates translate the image in the Picard variety and preserve this degree.

Introduce the formal series
\[
 R=1-z+Tz^2,\qquad A_0=\log(1/R)=\sum_{m\ge1} a_m z^m,\qquad
 A_i=(z\partial_z)^i A_0 \quad(i=1,2).
\]
The initial values $P_0=P_1=1$ and the recurrence $P_m=P_{m-1}-TP_{m-2}$ give $\sum_m P_m(T)z^m=1/R$. We express the Euler integral along the divisor map as
\begin{equation}\label{eq:sum}
 I_{g,\ell}(T)=\sum_{r=1}^{2\ell}\frac{1}{r!}
 \sum_{\substack{w_i\ge1\\\sum_i w_i=2\ell}} E(w)\prod_i a_{w_i}.
\end{equation}
At a point of multiplicity $m$, the contribution from $j$ labels is $[z^m]A_0^j/j!$. Indeed, the multinomial coefficient for distributing the $r$ labels over the support of the divisor converts $1/r!$ into the product of the local factorial denominators. Summing over $j$ gives $[z^m]\exp(A_0)=P_m(T)$ at each point.

Expand \eqref{eq:GB} using $\eta_i^2=0$ and substitute the result into \eqref{eq:sum}. The $g$ coordinates paired with the Picard point class contribute $A_2^g$. Each weight occurs squared, and the degree factor $g!$ cancels the factorial for these $g$ labels. Among the remaining coordinates, those contributing a point class from the numerator give $\exp((2-2g)A_0)$ after summation over their number. Choosing $j$ point classes from the reciprocal of the denominator gives $(-A_1)^j$. The $j!$ orders in the expansion cancel the factorial for these labels. Summing over $j$ gives
\[
 I_{g,\ell}(T)=[z^{2\ell}]\,
 \frac{A_2^g\exp((2-2g)A_0)}{1+A_1}.
\]
Using $1+A_1=(1-Tz^2)/R$ and $A_2=z(1-4Tz+Tz^2)/R^2$ gives \eqref{eq:coeff}.
\end{proof}

\section{Four poles of the nearby contribution}\label{sec:poles}
Set $\sigma=(-1)^{g-1}$ and $Q_g(x)=x^{g-1}\Poly_g(x)$. To determine how the nearby integral depends on $\ell$, we evaluate the four pole contributions in Proposition~\ref{prop:coeff} and add the correction from the square locus.
\begin{proposition}\label{prop:poles}
 For a general $L\in\Pic^\ell(C)$ and a general extension class $[e]$ as in Proposition~\ref{prop:coeff}, the nearby integral divided by the Jacobian character is
\begin{equation}\label{eq:poles}
 J_\ell(y):=x^{-g}\int_U D_a(y)\,d\chi(a)
 =\sigma [x(x-4)]^{g-1}(y^k+y^{-k})-Q_g(x)+\epsilon_k x^{g-1}.
\end{equation}
\end{proposition}
\begin{proof}
By~\eqref{eq:stalk}, the first part of the nearby integral has sign $(-1)^b=\sigma$. Adding the square contribution~\eqref{eq:epsilon} gives
\[
 J_\ell(y)=\sigma x^{d-g}I_{g,\ell}(x^{-1})+\epsilon_k x^{g-1}.
\]
Work over $\Q(v)$ and write $y=v^2$, $s=v+v^{-1}$ and $\Delta=v-v^{-1}$, so that $s^2=x$ and $\Delta^2=x-4$. Put $n=2\ell-g$. The substitution $z=sw$ in \eqref{eq:coeff} splits both denominator quadratics into linear factors. Dividing the coefficient of $w^n$ by $s^n$ gives
\begin{equation}\label{eq:four}
 x^{d-g}I_{g,\ell}(x^{-1})
 =s^{3g-2}[w^n]\,
 \frac{(1-4w/s+w^2)^g}
 {(1-vw)(1-v^{-1}w)(1-w)(1+w)} .
\end{equation}
The polynomial part of the fraction in \eqref{eq:four} has degree at most $2g-4<n$, since $n\ge3g-2$. For $r\in\{v,v^{-1},1,-1\}$, let $c_r$ be the coefficient of $(1-rw)^{-1}$ in the partial fraction expansion. Multiplying the fraction by $1-rw$ and setting $w=r^{-1}$ gives
\[
\begin{array}{c|c}
 r & s^g c_r\\ \hline
 v      & v^{2-g}\Delta^{2g-2}\\
 v^{-1} & v^{g-2}\Delta^{2g-2}\\
 1      & -2^{g-1}(s-2)^{g-1}\\
 -1     & \phantom{-}2^{g-1}(s+2)^{g-1}.
\end{array}
\]
For example, at $w=v^{-1}$ the numerator is $(v^{-1}\Delta^2/s)^g$ and the remaining denominator is $(1-v^{-2})^2$. At $w=1$ they are $(2(s-2)/s)^g$ and $2(2-s)$, respectively.

The coefficient of $w^n$ in the fraction is $\sum_r c_r r^n$. To compute $J_\ell$, multiply this sum by $\sigma s^{3g-2}$. Since $n+2-g=2k$, the terms indexed by $v$ and $v^{-1}$ contribute $\sigma[x(x-4)]^{g-1}(y^k+y^{-k})$. For the terms indexed by $1$ and $-1$, the identity $(-1)^n=(-1)^g$ gives the contribution
\[
 -2^{g-1}x^{g-1}\bigl((2-s)^{g-1}+(2+s)^{g-1}\bigr)=-Q_g(x).
\]
Adding the square-locus contribution $\epsilon_k x^{g-1}$ proves \eqref{eq:poles}.
\end{proof}

\paragraph{The six coefficients in genus three.}
Take $g=3$ and $\ell=5$. The cohomology ring of the twisted $\mathrm{PGL}_2$ moduli space gives $H_5$ independently of the second presentation used in Section~\ref{sec:comparison}. In the presentation of~\cite[Theorems 1.2.10 and 4.2.2]{dCHM}, the primitive exterior powers of the span of $\psi_1,\ldots,\psi_6$, of orders $r=0,1,2,3$, have signed dimensions $1,-6,14,-14$. Graded by half the perverse weight, the four corresponding quotient rings have dimensions $(1,2,4,5)$, $(1,2,3)$, $(1,2)$ and $(1)$ up to degree $3-r$, respectively. A class of degree $w$ in the $r$th quotient ring contributes in centred perverse degree $2(w+r)-7$. Relative hard Lefschetz supplies the opposite degrees. For example, the coefficient in degree $-1$ is $5-6\cdot3+14\cdot2-14=1$. Writing $S_j=y^j+y^{-j}$ gives
\[
 H_5(y)/x^3=S_7-4S_5+6S_3+S_1.
\]
For the nearby term, \eqref{eq:coeff} gives $I_{3,5}(T)=1-14T+73T^2-170T^3+152T^4-64T^5$. One obtains the same polynomial from \eqref{eq:GB} by inclusion--exclusion along the diagonals for each partition of ten, dividing by the factorials of the multiplicities of equal parts. The square locus is the complement of a smooth conic in $\PP^2$ and has Euler number one. By \eqref{eq:stalk},
\[
 \int_U D_a(y)\,d\chi(a)=x^{10}-14x^9+73x^8-170x^7+152x^6-63x^5.
\]
Using $S_0=2$, $S_1=x-2$ and $S_{j+1}=(x-2)S_j-S_{j-1}$, subtraction in \eqref{eq:diff} gives $F_N(x)=-8x^3+4x^4+31x^5+8x^6$. The coefficients in GV genera four through nine are therefore $(4,31,8,0,0,0)$. The same ring calculation, combined with \eqref{eq:coeff}, agrees with \eqref{eq:main} for all $28$ pairs with $2\le g\le8$ and $2g-1\le\ell\le2g+2$.

The ordinary character in~\cite[Definition 2.8(2)]{DK} includes the free trace space. At $x=0$ we have $y=-1$ and $S_j=-2$ for odd $j$, so the displayed formula for $H_5/x^3$ gives $[x^3]H_5=-8$. Restoring the trace multiplies $H_5$ by $\chi(\Q_V[3])=-1$. The genus-three coefficient of the full ordinary character is therefore $+8$, while~\cite[Proposition 4.1, p.~331]{DK} gives $-8$. For the local threefold with general extension the trace quadratic is nondegenerate and its factor is $+1$.

In degrees five and ten the unshifted nearby integral has coefficients $-63$ and $+1$. The restriction $P_j|_U[-1]$ in~\cite[Definition 2.14 and (2-3)]{DK} changes them to $+63$ and $-1$, respectively. The formula printed in~\cite[Proposition 4.2]{DK} gives $-64$ and $+1$ in those degrees. To see the correction in degree five, note that only divisors with all multiplicities even can contribute to $[T^5]I_{3,5}$. For each such divisor the top coefficient of the product of local factors is $(-1)^5$. Halving the divisor gives a section, up to scalar, of one of the $64$ line bundles $M$ with $M^2\simeq L^2$. For general $e$, the evaluation argument of Section~\ref{sec:chart} applies to all $64$ roots, and each family in $U$ is the complement of a smooth conic in $|M|=\PP^2$. This gives $-64$ in total. Only $M=L$ gives reducible spectral curves in $\Tot_C(L)$, and \eqref{eq:msv} adds $1$ to the unshifted coefficient. In degree ten the shifted sign also follows from $\dim U=7$ and $\chi(\Q_U[7])=-1$. For $g=4$ and $\ell=7$, the square locus for general $e$ is the complement of a smooth quadric surface in $\PP^3$ and has Euler number zero.

\section{Comparing two quotient degrees}\label{sec:comparison}
For a general presentation,~\eqref{eq:diff} identifies $H_\ell/x^g-J_\ell$ with the intrinsic character $F_N/x^g$. The two terms on the left can change when the quotient $N\twoheadrightarrow L$ changes. To compare the parity constraints for consecutive quotient degrees, we need a single bundle $N$ for which both presentations satisfy the hypotheses of the calculation.
\begin{lemma}\label{lem:two}
 Fix $C$ and $\ell\ge2g-1$. A general extension with quotient of degree $\ell$ has a middle term which also admits a presentation with quotient of degree $\ell+1$, such that the genericity conditions of Sections~\ref{sec:chart}--\ref{sec:abel} hold for both presentations.
\end{lemma}
\begin{proof}
Fix $j\in\{\ell,\ell+1\}$. Over the stack of rank-two bundles with determinant identified with $K$, the degree-$j$ line bundle quotients form the locally free locus of the relative Quot scheme. At a quotient $N\twoheadrightarrow L$, the obstruction space for the forgetful morphism is
\[
 \Ext^1_C(KL^{-1},L)=H^1(C,L^2K^{-1})=0
\]
because $\deg(L^2K^{-1})=2j-(2g-2)>2g-2$. The forgetful morphism is therefore smooth and open. Here the quotient line bundle varies with the quotient.

We impose the conditions of Sections~\ref{sec:chart}--\ref{sec:abel} on these presentations. Locally on $\Pic^j(C)$, a Poincar\'e line bundle gives a vector bundle of extension classes with fibres $H^0(C,L^2)^\vee$ of constant dimension. Properness of the weighted Abel maps makes the regular-value conditions on $L^2$ open. Over this locus the Abel fibres form proper families, so smoothness of the pulled-back hyperplane sections is open in $(L,[e])$. Global generation of $L$ and nondegeneracy of the trace quadratic are open as well. Generic smoothness, Bertini's theorem and the evaluation argument of Section~\ref{sec:chart} give a common nonempty open. Each quotient determines an extension with kernel $KL^{-1}$. We restrict to nonsplit extensions. The conditions are invariant under rescaling the kernel and quotient identifications and hence define an open substack of presentations.

Tensoring by the inverse of a theta characteristic identifies the fixed-determinant stack with $\operatorname{Bun}_{\mathrm{SL}_2}(C)$, which is irreducible by \cite[Proposition 5]{DS}. The open images for $j=\ell$ and $j=\ell+1$ therefore meet. Pulling their intersection back to the degree-$\ell$ presentations gives a nonempty open in the irreducible projective bundle of extension classes. Projection from this projective bundle is an open morphism. Thus $L$ ranges over a nonempty open subset of $\Pic^\ell(C)$ and, for each such $L$, the admissible classes form a nonempty open subset of $\PP\Ext^1_C(L,KL^{-1})$. Every resulting middle term admits the required second presentation.
\end{proof}

\begin{proof}[Proof of Theorem~\ref{thm:main}]
Choose $N$ as in Lemma~\ref{lem:two} and fix its determinant identification. Both charts carry Calabi--Yau orientations, and the local numerical perverse character is independent of this choice~\cite[Remark 2.9(1)]{KK}. Euler integration over the Chow image therefore gives the same $F_N$ for both presentations.

Let $\iota$ be the involution $y\mapsto-y$ on rational functions of $y$. It sends $x$ to $4-x$ and fixes $x(x-4)$. Set
\[
 G(y)=F_N(x)/x^g-Q_g(x).
\]
Combining \eqref{eq:diff} with the formula for $J_\ell$ in \eqref{eq:poles} gives
\begin{equation}\label{eq:G}
 G(y)+\epsilon_k x^{g-1}
    =H_\ell(y)/x^g-\sigma[x(x-4)]^{g-1}(y^k+y^{-k}).
\end{equation}
By Lemma~\ref{lem:parity}, $H_\ell(y)/x^g$ has parity $(-1)^k$ under $\iota$, as does the second term on the right. Changing the quotient degree from $\ell$ to $\ell+1$ keeps $G$ fixed and reverses this parity. For the even value, $\epsilon_k=0$ and hence $\iota G=G$. For the odd value, $\epsilon_k=1$ and the identity becomes
\[
 \iota G+(4-x)^{g-1}=-G-x^{g-1}.
\]
Substituting $\iota G=G$ gives $2G=-x^{g-1}-(4-x)^{g-1}$. The definitions of $G$ and $Q_g=x^{g-1}\Poly_g$ now give \eqref{eq:main}.
\end{proof}

\begin{proof}[Proof of Corollary~\ref{cor:lower}]
Fix $C$ and apply Lemma~\ref{lem:two} with $\ell=2g-1$. The open images for quotient degrees $2g-1$ and $2g$ meet in a nonempty open $G$ of the fixed-determinant bundle stack. Every $N\in G$ admits both presentations, so the proof of Theorem~\ref{thm:main} gives \eqref{eq:main} throughout $G$.

Suppose $2\ell\ge3g-3$. The map $L\mapsto K^2L^{-2}$ is finite and surjective onto $\Pic^a(C)$ with $a=4g-4-2\ell\le g-1$. If $a<0$ the effective locus is empty. If $0\le a\le g-1$ it is the image of $\operatorname{Sym}^a C$ and has dimension at most $a<g$. Equality $2\ell=3g-3$ gives precisely the theta divisor in $\Pic^{g-1}(C)$ as the effective locus. Removing the inverse image of the effective locus therefore leaves a nonempty open $P\subset\Pic^\ell(C)$ on which Serre duality gives
\[
 H^1(C,L^2K^{-1})\cong H^0(C,K^2L^{-2})^\vee=0 .
\]
Since $2\ell>2g-2$, the spaces $H^0(C,L^2)^\vee$ have constant positive dimension $2\ell+1-g$ over $P$. Their projectivizations form an irreducible projective bundle. As in Lemma~\ref{lem:two}, the nonsplit presentations over $P$ form a nonempty open substack of the quotient stack. By the vanishing above, the forgetful morphism is smooth there. Its image is open and meets $G$ by irreducibility. The condition $N\in G$ is independent of the kernel and quotient identifications and thus defines a nonempty open in the projective extension bundle over $P$. Its projection to $P$ is open and its fibres over the image are nonempty and open. This gives the asserted order of generality for $L$ and $[e]$.
\end{proof}

\paragraph{The genus-$g$ coefficient for nonzero extension classes.}
Fix $g\ge2$, $\ell\ge2g-1$ and a general $L\in\Pic^\ell(C)$. For every nonzero $e\in H^0(C,L^2)^\vee$, let $N_e$ be the middle term of the corresponding extension. Then
\begin{equation}\label{eq:trace-coefficient}
 n_{g,2[C]}(\Tot_C(N_e))=(-1)^{h^0(C,N_e)}\bigl(-2^{2g-3}\bigr).
\end{equation}
Indeed, the connecting map $\delta_e:H^0(C,L)\to H^1(C,KL^{-1})$ is cup product with the extension class. Under Serre duality its pairing with $t\in H^0(C,L)$ is $\langle\delta_e(s),t\rangle=e(st)$. Thus $\ker\delta_e=\operatorname{rad}q_e$. Since $\deg(KL^{-1})<0$, the cohomology sequence identifies this kernel with $H^0(C,N_e)$.

For a zero divisor of multiplicities $m_i$, we have $\sum_i\lfloor m_i/2\rfloor\le\ell$. The first term of \eqref{eq:stalk} is therefore divisible by $x^{d-\ell}=x^{2g-1}$, as is the square correction. Euler integration preserves this divisibility for every nonzero $e$. Since $g<2g-1$, the coefficient of $x^g$ comes entirely from the ordinary term $H_\ell$, multiplied by the trace sign $(-1)^{h^0(C,N_e)}$ of Section~\ref{sec:chart}. For a general extension with the same $L$ this sign is $+1$, and \eqref{eq:main} gives $[x^g]H_\ell=-4^{g-1}/2$. This proves \eqref{eq:trace-coefficient}.

For example, take $g=4$, $\ell=7$ and $e=\mathrm{ev}_p$ at any point $p\in C$, after trivializing $L$ at $p$. The general line bundle $L$ is basepoint free and has four independent sections, so $q_e(s)=s(p)^2$ has rank one and $h^0(C,N_e)=3$. Hence $n_{4,2[C]}(\Tot_C(N_e))=+32$. There is also a check independent of Theorem~\ref{thm:main}. The ordinary Hitchin coefficient in~\cite[Proposition 4.1]{DK} is $-32$. The free trace space has even dimension four, so removing it preserves this sign and $[x^4]H_7=-32$. The nearby integral is divisible by $x^7$ and the trace sign is $-1$. For this genus, \cite[Theorem 4.3, p.~333]{DK} states that the sheaf-theoretic invariant is $-32$ for every extension class. Point evaluation gives a counterexample to that assertion. The introductory statement~\cite[Theorem 1.3, p.~308]{DK} assumes a general extension.

\section{Comparison with local Gromov--Witten theory}\label{sec:GW}
A bundle $N$ is $2$-rigid if $H^0(\widetilde C,f^*N)=0$ for every degree-two stable map $f:\widetilde C\to C$. A lift of $f$ to $\Tot_C(N)$ is a section of $f^*N$, so $2$-rigidity forces every such lift to factor through the zero section. Bryan and Pandharipande prove that the stable rank-two bundles of determinant $K$ contain a nonempty open locus of $2$-rigid bundles~\cite[Theorem 2.2 and \S3]{BPrig}. Its inverse image in the stable bundle stack is a nonempty open substack $\mathcal R$ of the fixed-determinant stack. Their dimension estimate~\cite[Lemma 3.1]{BPrig} applies to the exceptional locus in the moduli of middle terms. A middle term may admit a positive-dimensional family of quotients, so the inverse image of that locus in the extension space of~\cite[Lemma 2.6]{DK} can have larger dimension.

For the degrees in Theorem~\ref{thm:main}, Lemma~\ref{lem:two} gives a nonempty open image of presentations satisfying the hypotheses of the calculation. For the lower degrees, the proof of Corollary~\ref{cor:lower} gives such an image over the locus $P$ where $H^1(C,L^2K^{-1})=0$. In either case the image meets $\mathcal R$ by irreducibility. The inverse image of this intersection in the projective extension bundle is nonempty and open. Projection to the Picard variety is open, with nonempty open fibres over the image. Thus in both results $N$ is $2$-rigid for a general $L$ and then a general $[e]$.

For a $2$-rigid $N$, the degree-two Gromov--Witten theory of $\Tot_C(N)$ agrees with the formal local theory of $C$~\cite[\S2, p.~99]{BPrig}. Put $u=2\sin(\lambda/2)$ and let $t$ record the degree over $C$. In the disconnected partition function of Bryan and Pandharipande~\cite[\S8]{BP}, written as in~\cite[Theorem A.1]{DK}, the coefficients of $t$ and $t^2$ are
\[
 u^{2g-2},\qquad
 u^{4g-4}\bigl((4+2u)^{g-1}+(4-2u)^{g-1}\bigr).
\]
The logarithm removes disconnected pairs of degree-one maps, subtracting $u^{4g-4}/2$ in degree two. A second subtraction removes double covers of the degree-one genus-$g$ contribution in the connected Gopakumar--Vafa expansion. Its contribution is
\[
 \tfrac12(2\sin\lambda)^{2g-2}
 =\tfrac12 u^{2g-2}(4-u^2)^{g-1}.
\]
Subtracting this covering contribution from the connected coefficient leaves $\sum_h n^{\rm GW}_{h,2[C]}u^{2h-2}$. Multiplying by $u^2$ and setting $x=u^2$ gives the right-hand side of \eqref{eq:main}. Thus the Gromov--Witten and Maulik--Toda invariants agree in every genus $h$ in class $2[C]$ under the hypotheses above.

\appendix
\section{A point-evaluation extension}\label{sec:evaluation}
Fix a genus-two curve $C$ and a point $p\in C$. Choose a general $L\in\Pic^3(C)$ satisfying the regular-value conditions of Proposition~\ref{prop:stalk} and $L^2\ne K(p)^2$. A trivialization of $L$ at $p$ defines the evaluation functional $e=\mathrm{ev}_p$ on $H^0(C,L^2)$. The corresponding $U$ parametrizes the divisors in $|L^2|$ that avoid $p$. Here $k=2$, $b=5$ and $d=6$. Since $L$ is basepoint free, $q_e(s)=s(p)^2$ has rank one on the two-dimensional trace space. Its radical has dimension one, so the trace factor of Section~\ref{sec:chart} has Euler characteristic $-1$.

Write $C^\circ=C\setminus\{p\}$. Let $E_i$ be the Euler number of the space of ordered pairs of effective divisors $(D_1,D_2)$ on $C^\circ$ with $\deg D_1=i$, $\deg D_2=6-i$ and $\mathcal O_C(D_1+D_2)\simeq L^2$. For $i\le2$, fix $D_1\in\operatorname{Sym}^i C^\circ$. The residual line bundle $L^2(-D_1)$ has degree at least four, so its divisors through $p$ form a hyperplane in its linear system. The fibre of choices for $D_2$ is the complement of this hyperplane and has Euler number one. Thus $E_i=\chi(\operatorname{Sym}^i C^\circ)$ for $i\le2$. The first three coefficients of $(1-t)^{-\chi(C^\circ)}=(1-t)^3$ give $(E_0,E_1,E_2)=(1,-3,3)$. Interchanging the divisors gives $E_{6-i}=E_i$.

In bidegree $(3,3)$, fix $M=\mathcal O_C(D_1)\in\Pic^3(C)$. The choices of $D_1$ and $D_2$ lie in the pencils $|M|$ and $|L^2M^{-1}|$, respectively, with the divisors through $p$ removed from each. By Riemann--Roch, $p$ is a base point of a degree-three pencil precisely when its line bundle is $K(p)$. Hence the fibre is empty at $M=K(p)$ and $M=L^2K(p)^{-1}$, and elsewhere it is a product of two affine lines. The exceptional points are distinct because $L^2\ne K(p)^2$. It follows that $E_3=\chi(\Pic^3(C))-2=-2$.

The ordered splittings determine every coefficient of the local integral. Write $u+v=1$ and $uv=T$. The recurrence for $P_m$ gives $P_m(T)=\sum_{j=0}^m u^jv^{m-j}$. At a point of multiplicity $m$ in $D$, the exponent $j$ records the multiplicity of $D_1$. Multiplying these factors over the support of $D$ therefore assigns weight $u^{\deg D_1}v^{\deg D_2}$ to each ordered splitting $D=D_1+D_2$. Integrating over $D$ gives
\[
 I_{\mathrm{ev}_p}(T)=\sum_{i=0}^6 E_i u^iv^{6-i}
 =(u-v)^4(u^2+uv+v^2)=(1-4T)^2(1-T).
\]
Expanding gives $I_{\mathrm{ev}_p}(T)=1-9T+24T^2-16T^3$. The square locus is $|L|=\PP^1$ with the unique divisor containing $p$ removed, so its Euler number is one. Proposition~\ref{prop:stalk} now gives the unshifted nearby integral
\[
 \int_U D_a(y)\,d\chi(a)=-x^6 I_{\mathrm{ev}_p}(x^{-1})-x^3
 =-x^6+9x^5-24x^4+15x^3 .
\]
In the ordinary Hitchin character of~\cite[Proposition 3.9]{DK}, the free trace direction contributes $\chi(\Q_V[2])=+1$. Thus the ordinary and traceless characters agree, giving
\begin{equation*}
 H_3(y)=-x^6+8x^5-18x^4+8x^3-2x^2\,.
\end{equation*}
For the vanishing cycles, the trace quadratic contributes $-1$. Multiplying the difference in~\eqref{eq:diff} by this sign gives
\[
 F_{N_e}(x)=-\left(H_3(y)-\int_U D_a(y)\,d\chi(a)\right)
 =x^5-6x^4+7x^3+2x^2.
\]
For a general extension with the same $L$, Theorem~\ref{thm:main} gives $F_N(x)=8x^3-2x^2$. Thus $n_{5,2[C]}=0$ for a general class and $n_{5,2[C]}=1$ for the point-evaluation class. The genus-two coefficient changes from $-2$ to $+2$, as predicted by \eqref{eq:trace-coefficient}. At $y=1$ we have $x=4$ and $H_3(1)=-32$. The unshifted nearby integral takes the value $-64$ at $\mathrm{ev}_p$, whereas \eqref{eq:poles} gives $-512$ for a general $[e]$. The corresponding values of the full polynomial are $F_{N_e}(4)=-32$ and $F_N(4)=480$. In particular, the generality hypothesis on $[e]$ in Proposition~\ref{prop:poles} is necessary.

\section*{Use of AI}
The author used OpenAI Codex to help develop and check proofs, consult the literature, draft and edit the manuscript, and write code for symbolic calculations and Lean proofs of selected algebraic steps. The author takes responsibility for the manuscript.

\phantomsection

\medskip
\noindent\begin{minipage}{\textwidth}
\small\raggedright
\textbf{Yexu Xing}\\
Fudan University, Shanghai, China\\
Shanghai Institute for Mathematics and Interdisciplinary Sciences (SIMIS), Shanghai, China\\[2pt]
\href{mailto:25114020022@m.fudan.edu.cn}{\nolinkurl{25114020022@m.fudan.edu.cn}}
\end{minipage}
\end{document}